%% file: mainDn.tex
\documentclass{amsart}
\usepackage[USenglish]{babel}
\usepackage[T1]{fontenc}
\usepackage{mathtools,amsthm,amsfonts,amssymb}
\usepackage{enumitem}
\usepackage{tikz}
\usepackage{xcolor}
\usepackage{cite}

\definecolor{darkblue}{rgb}{0,0,0.7}

\usepackage[colorlinks,allcolors=darkblue,backref=page]{hyperref}
\usepackage{zref-clever}
\zcsetup{cap=true,nameinlink=true,abbrev=false}
\zcLanguageSetup{english}{
  lastsep = {, and~}     % Oxford comma
}
\let\Cref\zcref

\newcommand{\defn}[1]{\textcolor{darkblue}{\emph{#1}}}

\numberwithin{equation}{section}
\renewcommand*{\backrefalt}[4]{%
  \ifcase #1 %
  \or
    ↑~#2%
  \else
    ↑~#2%
  \fi}

\setlist[itemize,2]{label=$\circ$}

\newtheorem{theorem}{Theorem}[section]
\newtheorem{lemma}[theorem]{Lemma}
\newtheorem{proposition}[theorem]{Proposition}
\newtheorem{corollary}[theorem]{Corollary}

\theoremstyle{definition}
\newtheorem{definition}[theorem]{Definition}
\newtheorem{example}[theorem]{Example}

\theoremstyle{remark}
\newtheorem{remark}[theorem]{Remark}	

\newcommand{\setreftype}[1]{%
    \AddToHook{env/#1/begin}{\zcsetup{countertype={theorem=#1}}}%
}

\setreftype{lemma}
\setreftype{proposition}
\setreftype{corollary}
\setreftype{definition}
\setreftype{example}
\setreftype{remark}

\newcommand{\Pal}{\operatorname{Pal}}

\title[Poincaré polynomials in $\mathrm{SO}(2n)/B$]{Poincaré polynomials of smooth Schubert varieties in $\mathrm{SO}(2n)/B$}

\author{Gaston Burrull}
\address{(Gaston Burrull) \newline \indent International Institute for Mathematical Sciences, Jilin University, No.\ 2699 Qianjin Street, Changchun 130012, Jilin, P.R.\ China}
\email{grburrul@gmail.com}


\begin{document}
\input{0_abstractDn}
\maketitle
\input{1_introDn}
\input{2_prelimDn}
\input{3_type_A_partDn}
\input{4_type_D_realizationDn}
\input{5_proof_main_thm_Dn}
\input{acknowledgementsDn}

%%%%%%%%%%%%%%% BIBLIOGRAPHY %%%%%%%%%%%%%%%

\end{document}

%% file: 0_abstractDn.tex
\begin{abstract}
    We classify the Poincaré polynomials of smooth Schubert varieties in $\mathrm{SO}(2n,\mathbb C)/B$.
    Our classification consists of all Poincaré polynomials of smooth Schubert varieties in $\mathrm{SL}(n+1,\mathbb C)/B$, except for $[n+1]_q!$, together with a subset of Poincaré polynomials of Kempf varieties in~$\mathrm{SO}(2n+1,\mathbb C)/B$.
    Consequently, every such polynomial is the Poincaré polynomial of a rationally smooth Schubert variety in $\mathrm{SO}(2n+1,\mathbb C)/B$.
\end{abstract}

%% file: 1_introDn.tex
\section{Introduction}

Let $G$ be a connected complex reductive group, $B\subseteq G$
a Borel subgroup, and $W$ its Weyl group.
For $w\in W$, let $X_w\subseteq G/B$ be the corresponding
Schubert variety.
Its even Betti numbers are encoded by the \defn{Poincar\'e polynomial}
\[
    P_w(q)=\sum_{i\geq 0}
    \dim_{\mathbb Q}H^{2i}(X_w,\mathbb Q)\,q^i.
\]
Equivalently, $P_w(q)$ is the rank-generating polynomial
of the lower Bruhat interval $[\mathrm{id},w]$.

Poincar\'e polynomials of Schubert varieties have been extensively studied from geometric and combinatorial perspectives.
For the reader's convenience, we have compiled a substantial---though possibly incomplete---list of references concerning their factorization, explicit formulas, coefficient inequalities, and connections with rational smoothness, hyperplane arrangements, Billey--Postnikov decompositions, and Lehmer codes~\cite{Gas98, Bil98, BP05, OPY08, BE09, OY10, AC12, RS14, Slo15, RS16, AR18, MOY19, OR22, OR26, BMT26, BS26, Bur26, GG26, AGR26, BLZZ26}.

We say that \(w\in W\) is \defn{smooth} if \(X_w\) is smooth, and \defn{rationally smooth} if \(X_w\) is rationally smooth.
By the Carrell--Peterson criterion, \(w\) is rationally smooth if and only if \(P_w(q)\) is palindromic~\cite{Car94}.
Moreover, smoothness and rational smoothness are equivalent in simply-laced types~\cite{CK03}.
We are interested in determining the distinct Poincar\'e polynomials arising from rationally smooth Schubert varieties.

In this paper, we consider \(G=\mathrm{SO}(2n,\mathbb C)\) and classify the Poincar\'e polynomials of smooth Schubert varieties in \(G/B\).
For \(n\geq 4\), the Weyl group of \(G\) is of type~\(D_n\).

Our starting point is the classification of Poincar\'e polynomials of rationally smooth Schubert varieties in type $B_n$, corresponding to $G=\mathrm{SO}(2n+1,\mathbb C)$~\cite{Bur26}.
It expresses them as the union of two families:
\begin{itemize}
    \item \textbf{type $A$ family}: those of smooth Schubert varieties in
    $\mathrm{SL}(n+1,\mathbb C)/B$.
    \item \textbf{type $B$ family}: those of Kempf varieties in $\mathrm{SO}(2n+1,\mathbb C)/B$ (see~\cite{Lak76}).
\end{itemize}
For \(n\geq4\), we show that the classification in type \(D_n\) is obtained by replacing each of these two families by a proper subfamily.
From the type \(A\) family we retain all polynomials except that of the full flag variety.
From the type \(B\) family we retain the polynomials indexed by reflected bounded-growth \(n\)-tuples beginning with the exponents of type \(D_k\) for some \(4\leq k\leq n\).
In particular, every Poincar\'e polynomial of a smooth Schubert variety in type \(D_n\) also occurs in type \(B_n\).
This does not follow merely from the inclusion of the corresponding Weyl groups, since their length functions and Bruhat orders differ.

Our proof uses Billey--Postnikov (BP) decompositions both to realize the polynomials in these two subfamilies and to show that together they exhaust the Poincar\'e polynomials of smooth Schubert varieties in type~\(D_n\).

We denote by \(W(Z)\) the Weyl group of type \(Z\).
For a subset \(X\subseteq W(Z)\), write
\[
    \Pal(X):=\{P_w(q):w\in X,\ P_w(q)\text{ is palindromic}\}.
\]
We use the shorthand \(\Pal(Z):=\Pal(W(Z))\).
Thus, our goal is to describe the set
\[
    \Pal(D_n)=\{P_w(q):w\in W(D_n)\text{ is smooth}\}.
\]

For \(m\geq 1\), let
\[
    [m]_q=1+q+\cdots+q^{m-1}\quad\text{ and }\quad [m]_q!=[2]_q[3]_q\cdots [m]_q.
\]
For a tuple \(\mathbf{a}=(a_1,\ldots,a_r)\) of nonnegative integers, its \defn{\(q\)-integer product} is
\[
    \Pi_q(\mathbf{a}):=\prod_{i=1}^r[a_i+1]_q,
\]
and we write \(\Pi_q(\mathcal X)=\{\Pi_q(\mathbf{a}):\mathbf{a}\in\mathcal X\}\) for a
collection \(\mathcal X\) of tuples.

Recall from~\cite{Bur26} that a \defn{reflected bounded-growth tuple} (or \defn{rbg tuple}) is an integer tuple $\mathbf{a}=(a_1,\ldots,a_n)$ satisfying
\[
    0\le a_i\le 2i-1\quad(1\le i\le n),
\]
and, for $2\le i\le n$, the \defn{reflected bound}
\begin{equation}\label{eq:reflected-bound}
    a_{i-1}<2i-3\quad\Longrightarrow\quad
    a_i\le\min\{a_{i-1}+1, 2i-3-a_{i-1}\}.
\end{equation}
We write $\mathcal C_n$ for the set of these tuples.

\begin{definition}\label{def:delta-T}
    For each \(k\geq4\), let \(\delta_k:=(1,3,5,\ldots,2k-3,k-1)\) be the tuple of exponents of the Weyl group of type \(D_k\).
    Define
    \[
        \mathcal T_n:=
        \left\{
            \mathbf{a}=(a_1,\ldots,a_n)\in\mathcal C_n:
            (a_1,\ldots,a_k)=\delta_k
            \text{ for some }4\leq k\leq n
        \right\}.
    \]
\end{definition}

As we show in \Cref{lem:rbg-after-D-prefix}, we could equivalently define \(\mathcal T_n\) as the set of integer tuples \((\delta_k,a_{k+1},\ldots,a_n)\), for some \(4\leq k\leq n\), satisfying
\[
    0\leq a_i\leq a_{i-1}+1\qquad(k<i\leq n).
\]
Our definition makes the inclusion \(\mathcal T_n\subseteq\mathcal C_n\) immediate, which will be useful when comparing the classifications in types \(B\) and \(D\).

Recall that \([n+1]_q!=\Pi_q(0,1,\ldots,n)\) is the Poincar\'e polynomial of the full flag variety of type \(A_n\).
We write
\[
    \Pal^{<}(A_n):=\Pal(A_n)\setminus\{[n+1]_q!\}
\]
for the set of polynomials in \(\Pal(A_n)\) of degree strictly less than \(\binom{n+1}{2}\).

We can now state our main theorem.
\begin{theorem}\label{thm:main}
    For every \(n\geq4\), we have
    \begin{equation}\label{eq:main-equation}
        \Pal(D_n)
        =
        \Pi_q(\mathcal T_n)\cup\Pal^{<}(A_n).
    \end{equation}
    Moreover,
    \[
        \Pal(D_n)\cap\Pal(A_n)
        =
        \Pal^{<}(A_n).
    \]
\end{theorem}

We refer to \(\Pal^{<}(A_n)\) and \(\Pi_q(\mathcal T_n)\) as the \defn{type \(A\) subfamily} and the \defn{type \(B\) subfamily}, respectively.
These subfamilies need not be disjoint (see \Cref{ex:D6-realization}).

The cases \(1\leq n\leq 3\), which are excluded from \Cref{thm:main}, are elementary.
Indeed, \(\mathrm{SO}(2,\mathbb C)/B\) is a point,
\[
    \mathrm{SO}(4,\mathbb C)/B\cong\mathbb{CP}^1\times\mathbb{CP}^1
    \quad\text{and}\quad
    \mathrm{SO}(6,\mathbb C)/B\cong\mathrm{SL}(4,\mathbb C)/B.
\]
Thus, interpreting \(W(D_n)\) as the Weyl group of \(\mathrm{SO}(2n,\mathbb C)\) in these low ranks, we have
\[
    \Pal(D_1)=\{1\},\quad
    \Pal(D_2)=\{1,[2]_q,[2]_q^2\},\quad
    \Pal(D_3)=\Pal(A_3).
\]

To compare our classification with that in type \(B_n\), we recall the following result.
\begin{theorem}[See~{\cite{Bur26}}]\label{thm:Bn_comb}
    \(
        \Pal(B_n)
        =
        \Pi_q(\mathcal C_n)\cup\Pal(A_n).
    \)
\end{theorem}

\begin{corollary}\label{cor:PalDn_subset_PalBn}
    For every \(n\geq1\), we have \(\Pal(D_n)\subsetneq\Pal(B_n)\).
\end{corollary}

\begin{proof}
    For \(n\geq4\), we have
    \[
        \Pal^{<}(A_n)\subsetneq\Pal(A_n)
        \quad\text{and}\quad
        \Pi_q(\mathcal T_n)\subsetneq\Pi_q(\mathcal C_n).
    \]
    The first inclusion follows from the definition of \(\Pal^{<}(A_n)\), and the second from \(\mathcal T_n\subseteq\mathcal C_n\) and the fact that \(1\in\Pi_q(\mathcal C_n)\setminus\Pi_q(\mathcal T_n)\).
    Thus \(\Pal(D_n)\subseteq\Pal(B_n)\) by \Cref{thm:main,thm:Bn_comb}.
    For \(1\leq n\leq3\), the inclusion follows from the low-rank cases above.

    Finally, the inclusion is strict since the Poincar\'e polynomial of the full flag variety of type \(B_n\) has degree \(n^2\), whereas every polynomial in \(\Pal(D_n)\) has degree at most \(n(n-1)\).
\end{proof}

Palindromic Poincar\'e polynomials in finite Weyl groups admit the following characterization.
\begin{theorem}[See~\cite{AC12,Gas98,Bil98,BP05,Slo15}]
    Let \(W\) be a finite Weyl group and \(w\in W\).
    Then \(P_w(q)\) is palindromic if and only if there is a sequence \(\mathbf{a}\) of non-negative integers such that \(P_w(q)=\Pi_q(\mathbf{a})\).
\end{theorem}

This motivates the following notion.
A \defn{combinatorial description} of a set \(\mathcal P\) of palindromic Poincar\'e polynomials is a set \(\mathcal X\) of tuples such that \(\Pi_q(\mathcal X)=\mathcal P\).

For \(m\geq1\), define
\[
    F_m^{\uparrow}:=\{(b_0,\ldots,b_{m-1}):b_0=0, b_i\in\{b_{i-1},b_{i-1}+1\}\text{ for }1\le i<m\}.
\]
We also write \(F_m^{\uparrow,<}:=F_m^\uparrow\setminus\{(0,1,\ldots,m-1)\}\).
The following theorem gives a combinatorial description of \(\Pal(A_n)\).

\begin{theorem}[Bolognini and Sentinelli~{\cite[Section~6]{BS26}}]\label{thmBS:PalSn-is-fubini}
    \(\Pal(A_n)=\Pi_q(F_{n+1}^{\uparrow})\).
\end{theorem}

Since \(b_i\leq i\) for every \((b_0,\ldots,b_n)\in F_{n+1}^{\uparrow}\), only \((0,1,\ldots,n)\) gives a \(q\)-integer product of degree \(\binom{n+1}{2}\) in this family.
Thus \Cref{thmBS:PalSn-is-fubini} gives
\begin{equation}\label{eq:proper-type-A}
    \Pal^{<}(A_n)=\Pi_q(F_{n+1}^{\uparrow,<}).
\end{equation}
Combining \Cref{thm:main,thm:Bn_comb,thmBS:PalSn-is-fubini} with~\eqref{eq:proper-type-A}, we obtain the following combinatorial descriptions for all classical types:
\begin{equation}\label{eq:combinatorial_descriptions}
    \begin{aligned}
        \Pal(A_n)&=\Pi_q(F_{n+1}^{\uparrow}),\\
        \Pal(B_n)&=\Pi_q(\mathcal C_n\cup F_{n+1}^{\uparrow})=\Pal(C_n),\\
        \Pal(D_n)&=\Pi_q(\mathcal T_n\cup F_{n+1}^{\uparrow,<})\quad (n\geq 4).
    \end{aligned}
\end{equation}

\begin{example}[Poincar\'e polynomials of smooth Schubert varieties in~\(\mathrm{SO}(8,\mathbb C)/B\)]
\label{ex:palindromic-polynomials-D4}
    In this example, we omit commas and parentheses when writing tuples.
    We have $\Pal(A_4)=\Pi_q(F_5^\uparrow)$, where
    \[
        F_5^{\uparrow}
        =
        \left\{
        \begin{gathered}
            00000,\ 00001,\ 00011,\ 00012,
            00111,\ 00112,\ 00122,\ 00123,\\
            01111,\ 01112,\ 01122,\ 01123,
            01222,\ 01223,\ 01233,\ 01234
        \end{gathered}
        \right\}.
    \]
    In type~\(D_4\), all of these polynomials occur except
    \[
        \Pi_q(01234)=[5]_q!.
    \]
    Note that \(\mathcal T_4=\{\delta_4\}\) and \(\delta_4=1353\).
    Since \(\deg\Pi_q(\delta_4)=12>10=\deg[5]_q!\), we have
    \[
        \Pi_q(\delta_4)=[2]_q[4]_q^2[6]_q\notin\Pi_q(F_5^{\uparrow}).
    \]
    Consequently,
    \[
        \Pal(D_4)
        =
        \Pi_q(\{1353\})\uplus\Pi_q(F_5^{\uparrow,<})
        =
        \Pi_q(\{1353\}\uplus F_5^{\uparrow,<}).
    \]
\end{example}

The paper is organized as follows.
In \Cref{sec:preliminaries}, we recall basic results on BP decompositions, describe two kinds of chain BP decompositions in type~\(D\), and recall a Lehmer code for \(S_n\).
In \Cref{sec:type-A-realization,sec:type-B-realization}, we realize the polynomials in the type \(A\) and type \(B\) subfamilies, respectively.
Finally, in \Cref{sec:proof}, we use two factorization rules adapted from Billey to prove that these subfamilies exhaust \(\Pal(D_n)\).

%% file: 2_prelimDn.tex
\section{Preliminaries}\label{sec:preliminaries}

Let \(W\) be a finite Weyl group with set of simple reflections \(S\).

For \(x\in W\), let
\[
    D_L(x):=\{s\in S:\ell(sx)<\ell(x)\}
    \quad\text{and}\quad
    D_R(x):=\{s\in S:\ell(xs)<\ell(x)\}
\]
denote its left and right descent sets, respectively.
Note that \(D_R(x)=D_L(x^{-1})\).

\begin{definition}\label{def:BP-and-parabolic}
    For \(J\subseteq S\), let \(W_J=\langle J\rangle\) and let \(W^J\) be the set of minimal representatives of \(W/W_J\).
    Every \(w\in W\) has a unique parabolic decomposition \(w=vu\), where \(v\in W^J\) and \(u\in W_J\).
    For \(v\in W^J\), define the \defn{parabolic Poincar\'e polynomial}
    \[
        P_v^J(q):=\sum_{\substack{x\in W^J\\x\leq v}}q^{\ell(x)}.
    \]
    The decomposition \(w=vu\) is called a \defn{Billey--Postnikov (BP) decomposition} if
    \[
        P_w(q)=P_v^J(q)P_u(q).
    \]
    A BP decomposition \(w=vu\) is called a \defn{chain BP decomposition} if \([\mathrm{id},v]\cap W^J\) is a chain.
\end{definition}

\begin{lemma}[Billey--Postnikov~{\cite[Lemma~6.6(1)]{BP05}}]\label{lem:parabolic-smoothness}
    Let \(w=vu\) be a parabolic decomposition with respect to \(J\subseteq S\).
    If \(w\) is rationally smooth, then so is \(u\).
\end{lemma}

\begin{definition}
    We define the \defn{support} of \(w\) by \(S(w):=\{s\in S:s\leq w\}\).
    By the subword property, \(S(w)\) is the set of simple reflections appearing in any reduced expression for \(w\).
\end{definition}
\begin{theorem}[Richmond--Slofstra~{\cite[Lemma~2.2]{RS14}}]\label{thm:BP-criterion}
    A parabolic decomposition \(w=vu\) with respect to \(J\) is a BP decomposition if and only if
    \[
        S(v)\cap J\subseteq D_L(u).
    \]
\end{theorem}

We denote the longest element of a finite Weyl group \(W\) by \(w_0(W)\), or simply \(w_0(Z)\) when \(W=W(Z)\).

\begin{remark}\label{rem:parabolic-divisibility}
    Let \(w\in W\) and suppose that \(J\subseteq D_R(w)\).
    Then \(P_{w_0(W_J)}(q)\) divides \(P_w(q)\).
    Indeed, by~\cite[Corollary~2.4.5(ii)]{BB05}, \(w\) is the maximal-length representative of \(wW_J\).
    Thus the parabolic decomposition of \(w\) with respect to \(J\) is \(w=vw_0(W_J)\).
    Since \(D_L(w_0(W_J))=J\), \Cref{thm:BP-criterion} gives
    \[
        P_w(q)=P_v^J(q)P_{w_0(W_J)}(q).
    \]
\end{remark}

\begin{definition}[{See~\cite{RS16}}]\label{def:connected}
    A subset \(J\subseteq S\) is \defn{connected} if the Dynkin diagram of \(W_J\) is connected.
    The \defn{connected components} of \(J\) are its maximal connected subsets.
\end{definition}

The following lemma makes explicit some observations used in~\cite[(d.4)]{Slo15} and in the proof of~\cite[Theorem~6.1]{RS16}.
The connectedness assertion appears in~\cite[p.~720]{Slo15}.
We include a proof for completeness.

\begin{lemma}\label{lem:BP-proper-connected-support}
    Let \(w\in W\) satisfy \(S(w)=S\) and \(w\neq w_0(W)\).
    Suppose that \(w=vu\) is a BP decomposition with respect to \(J=S\setminus\{s\}\) for some \(s\in S\) and that \(v\) is the maximum element of \(W_{S(v)}\cap W^J\).
    Then \(S(v)\) is a proper connected subset of \(S\) containing \(s\).
\end{lemma}

\begin{proof}
    We claim that every connected component of \(S(v)\) contains \(s\).
    Indeed, let \(I\) be a connected component of \(S(v)\) and fix a reduced expression of \(v\).
    Let \(t\) be the rightmost letter in this expression belonging to \(I\).
    Since all letters to the right of \(t\) belong to other connected components, they commute with \(t\).
    Thus we can move \(t\) to the end of the reduced expression, so \(t\in D_R(v)\).
    Since \(v\in W^J\), we have \(D_R(v)\subseteq S\setminus J=\{s\}\), and hence \(t=s\).
    This proves the claim.
    Since \(S(w)=S\) and \(u\in W_J\), we have \(v\neq\mathrm{id}\).
    Thus \(S(v)\) is a connected subset of \(S\) containing \(s\).

    Suppose that \(S(v)=S\).
    By \Cref{thm:BP-criterion}, we have \(J\subseteq D_L(u)\).
    Since \(u\in W_J\), we obtain \(D_L(u)=J\), so \(u\) is the longest element of \(W_J\).
    Moreover, since \(W_{S(v)}=W\), \(v\) is the maximum element of \(W^J\).
    By length additivity of parabolic decompositions, \(w=vu\) is the longest element of \(W\), a contradiction.
\end{proof}

\subsection{The Weyl group of type \texorpdfstring{\(D_n\)}{Dn}}

The group of signed permutations on \(n\) letters is isomorphic to \(W(B_n)\).
Let \(W_n\) be its subgroup consisting of signed permutations with an even number of negative entries.
Then \(W_n\cong W(D_n)\), with standard Coxeter generating set \(S=\{s_0,s_1,\ldots,s_{n-1}\}\).
We write the elements of \(W_n\) in one-line notation as
\[
    w=w_1\cdots w_n.
\]
We use a bar for negation, so that $\overline{w_i}=-w_i$.

\begin{figure}[htbp]
\centering
\begin{tikzpicture}[
    vertex/.style={circle,draw,fill=white,inner sep=0pt,
                   outer sep=0pt,minimum size=4.2pt}
]
    \node[vertex] (s0) at (0,0.81) {};
    \node[vertex] (s1) at (0,-0.81) {};
    \node[vertex] (s2) at (1.08,0) {};
    \node[vertex] (s3) at (2.16,0) {};
    \node (dots) at (3.24,0) {$\cdots$};
    \node[vertex] (sn) at (4.32,0) {};

    \draw (s0)--(s2) (s1)--(s2) (s2)--(s3)--(dots)--(sn);

    \node at (-0.57,0.81) {$s_0$};
    \node at (-0.57,-0.81) {$s_1$};
    \node at (1.08,-0.55) {$s_2$};
    \node at (2.16,-0.55) {$s_3$};
    \node at (4.32,-0.55) {$s_{n-1}$};
\end{tikzpicture}
\caption{The Coxeter graph of \(W_n\).}
\label{fig:Dn-Coxeter}
\end{figure}
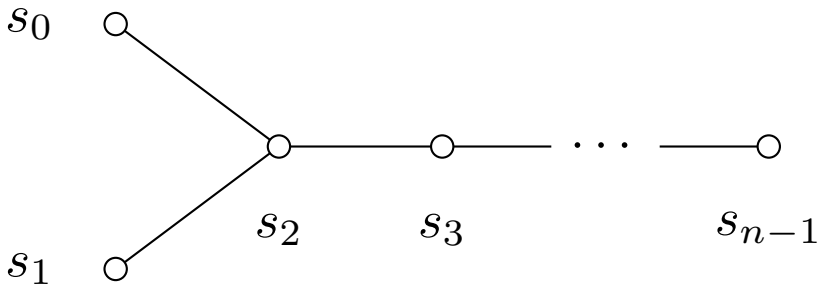

The Coxeter graph of \(W_n\) is shown in \Cref{fig:Dn-Coxeter}.
Two distinct simple reflections commute if and only if the corresponding vertices are not adjacent.
Otherwise, their product has order \(3\).

For \(1\le i\le n-1\), right multiplication by \(s_i\) interchanges the entries in positions \(i\) and \(i+1\), while
\[
    w_1w_2w_3\cdots w_n s_0
    =
    \overline{w_2}\,\overline{w_1}\,w_3\cdots w_n.
\]

\begin{proposition}[See~{\cite[Proposition~8.2.2]{BB05}}]\label{prop:descent_set_type_D}
    Let \(x\in W_n\) and write \(x^{-1}=y_1\cdots y_n\).
    Then
    \begin{align*}
        s_0\in D_L(x)\quad&\Longleftrightarrow\quad -y_1>y_2,\\
        s_j\in D_L(x)\quad&\Longleftrightarrow\quad y_j>y_{j+1}
        \quad(1\leq j\leq n-1).
    \end{align*}
\end{proposition}

For the rest of this section, \(W_J\) and \(W^J\) refer to the ambient group \(W_n\).
We interpret index ranges with lower endpoint greater than upper endpoint as empty.
For instance, \(\{s_2,\ldots,s_r\}=\varnothing\) for \(r=0,1\).
We also regard sequences of length at most one as decreasing.

\subsection{Chain BP decompositions of type \texorpdfstring{\(D_n/A_{n-1}\)}{Dn/An-1}}
\label{subsec:type A chain BP}

Let \(J_0:=\{s_1,\ldots,s_{n-1}\}\) and denote by \(S_n:=W_{J_0}\) the standard parabolic subgroup of unsigned permutations in \(W_n\).
Then \(S_n\cong W(A_{n-1})\).

\begin{remark}\label{rem:type-A-minimal-representatives}
    By \Cref{prop:descent_set_type_D}, we have
    \[
        W^{J_0}=\{v\in W_n:v_1<\cdots<v_n\}.
    \]
    Since right multiplication by elements of \(S_n\) permutes the positions, the minimal representative of \(wS_n\) is obtained by arranging the entries of \(w\) in increasing order.
\end{remark}

\begin{definition}\label{def:v_min_rep_Sn}
    For \(0\leq r\leq n-1\), set
    \[
        c_0(r):=
        \begin{cases}
            \mathrm{id}, & r=0,\\
            s_0, & r=1,\\
            s_r\cdots s_2s_0, & r>1.
        \end{cases}
    \]
\end{definition}

We first consider a chain in the parabolic quotient \(W_n/S_n\).
\begin{lemma}\label{lem:type-A-chain}
    The element \(c_0(r)\) lies in \(W^{J_0}\) and satisfies \(\ell(c_0(r))=r\).
    Moreover, the parabolic Bruhat interval \([\mathrm{id},c_0(r)]\cap W^{J_0}\) is the chain \(c_0(0)<\cdots<c_0(r)\), and
    \[
        P_{c_0(r)}^{J_0}(q)=[r+1]_q.
    \]
\end{lemma}
\begin{proof}
    The case \(r=0\) is immediate.
    For \(r\geq1\), the defining expression of \(c_0(r)\) is its unique reduced expression, and its only right descent is \(s_0\).
    The chain assertion follows from~\cite[Definition~3.4 and Theorem~3.5(a)]{New23}.
\end{proof}

The BP criterion for these elements admits a simple description.
\begin{lemma}\label{lem:type-A-chain-BP}
    Let \(0\leq r\leq n-1\) and \(x\in S_n\).
    Then \(c_0(r)x\) is a BP decomposition if and only if the entries of \(x^{-1}\) in positions \(2,\ldots,r+1\) are decreasing.
    In this case, \(P_{c_0(r)x}(q)=[r+1]_qP_x(q)\).
\end{lemma}

\begin{proof}
    We have \(S(c_0(r))\cap J_0=\{s_2,\ldots,s_r\}\).
    By \Cref{thm:BP-criterion}, \(c_0(r)x\) is a BP decomposition if and only if
    \[
        \{s_2,\ldots,s_r\}\subseteq D_L(x).
    \]
    By \Cref{prop:descent_set_type_D}, this is equivalent to the entries of \(x^{-1}\) in positions \(2,\ldots,r+1\) being decreasing.
    The factorization follows from the definition of a BP decomposition and \Cref{lem:type-A-chain}.
\end{proof}

\subsection{Chain BP decompositions of type \texorpdfstring{\(D_i/D_{i-1}\)}{Di/Di-1}}
\label{subsec:type D chain BP}

Let \(J_n=S\).
For \(3\leq i< n\), set
\[
    J_i:=\{s_0,\ldots,s_{i-1}\},
    \quad
    W_i:=\langle J_i\rangle.
\]
This gives a chain of standard parabolic subgroups
\[
    W_3\subset W_4\subset\cdots\subset W_n,
\]
where \(W_3\cong W(A_3)\) and \(W_i\cong W(D_i)\) for \(4\leq i\leq n\).
When working in \(W_i\), we omit the fixed entries \(i+1,\ldots,n\) from the one-line notation.

\begin{definition}\label{def:cr_minrep}
    For $4\leq i\leq n$, let $W^{\langle i-1\rangle}$ denote the set of minimal representatives of the left cosets $W_i/W_{i-1}$.
    Thus, 
    \[
        W^{\langle i-1\rangle}
        =W_i\cap W^{J_{i-1}}.
    \]
    For \(y\in W^{\langle i-1\rangle}\), we denote its parabolic Poincar\'e polynomial by
    \[
        P^{\langle i-1\rangle}_y(q):=P^{J_{i-1}}_y(q).
    \]
    For $0\leq r\leq i-1$, set
    \[
        c_i(r):=
        \begin{cases}
            \mathrm{id}, & r=0,\\
            s_{i-r}s_{i-r+1}\cdots s_{i-1}, & r>0.
        \end{cases}
    \]
\end{definition}

The quotient has two representatives of length $i-1$, namely $s_1s_2\cdots s_{i-1}$ and $s_0s_2\cdots s_{i-1}$, and every representative of greater length lies above both. Consequently, any principal quotient interval that is a chain has length at most $i-1$.

\begin{theorem}[Stembridge~{\cite[Part~II]{Ste97}}]\label{thm:Stembridge}
    The element $c_i(r)$ lies in $W^{\langle i-1\rangle}$ and satisfies $\ell(c_i(r))=r$.
    Moreover, the parabolic Bruhat interval \([\mathrm{id},c_i(r)]\cap W^{\langle i-1\rangle}\) is the chain \(c_i(0)<\cdots<c_i(r)\), and    \[
        P^{\langle i-1 \rangle}_{c_i(r)}(q)=[r+1]_q.
    \]
\end{theorem}

The next lemma is analogous to \Cref{lem:type-A-chain-BP}.
\begin{lemma}\label{lem:type-D-chain-BP}
    Let \(0\leq r\leq i-1\) and \(x\in W_{i-1}\).
    Then \(c_i(r)x\) is a BP decomposition if and only if the last \(r\) entries of \(x^{-1}\) are decreasing.
    In this case, \(P_{c_i(r)x}(q)=[r+1]_qP_x(q)\).
\end{lemma}

\begin{proof}
    We have \(S(c_i(r))\cap J_{i-1}=\{s_{i-r},\ldots,s_{i-2}\}\).
    By \Cref{thm:BP-criterion}, \(c_i(r)x\) is a BP decomposition if and only if
    \[
        \{s_{i-r},\ldots,s_{i-2}\}\subseteq D_L(x).
    \]
    By \Cref{prop:descent_set_type_D}, this is equivalent to the last \(r\) entries of \(x^{-1}\) being decreasing.
    The factorization follows from the definition of a BP decomposition and \Cref{thm:Stembridge}.
\end{proof}

The following lemma shows how these chain BP decompositions propagate to the next rank.
\begin{lemma}\label{lem:BP-decomposition}
    Let \(4\leq i<n\), \(x\in W_{i-1}\), and \(0\leq r\leq i-1\).
    If \(c_i(r)x\) is a BP decomposition, then \(c_{i+1}(r')c_i(r)x\) is a BP decomposition for every \(0\leq r'\leq r+1\).
\end{lemma}
\begin{proof}
    Put \(w=c_i(r)x\).
    By \Cref{lem:type-D-chain-BP}, the last \(r\) entries of \(x^{-1}\) are decreasing.
    Since \(w^{-1}=x^{-1}c_i(r)^{-1}\), the one-line notation of \(w^{-1}\) is obtained by inserting \(i\) at position \(i-r\) in that of \(x^{-1}\).
    Thus the last \(r+1\) entries of \(w^{-1}\) are decreasing.
    Applying \Cref{lem:type-D-chain-BP} in rank \(i+1\) gives the result for every \(0\leq r'\leq r+1\).
\end{proof}

\subsection{A Lehmer code for \texorpdfstring{\(S_n\)}{Sn}}
To realize the type \(A\) subfamily in \Cref{sec:type-A-realization}, we use the following Lehmer code for \(S_n\).

\begin{definition}[See~\cite{Man01,Ker99,BS26}]\label{def:Lehmer-code-for-Sn}
    Define the Lehmer code \(L_n\) as the bijection
    \[
        L_n\colon S_n\longrightarrow\prod_{j=0}^{n-1}\{0,\ldots,j\},
    \]
    where, for \(w=w_1\cdots w_n\in S_n\),
    \[
        L_n(w)_{k-1}=\#\{i<k:(w^{-1})_i>(w^{-1})_k\}
        \quad (1\leq k\leq n).
    \]
\end{definition}

Let \(U_n\subseteq S_n\) be the set of \defn{unimodal permutations}, i.e., those whose entries increase up to \(n\) and then decrease.

The following result realizes the polynomials in \Cref{thmBS:PalSn-is-fubini} by unimodal permutations.
\begin{proposition}[Bolognini--Sentinelli~\cite{BS26}]\label{prop:type-A-Lehmer}
    The Lehmer code \(L_n\) restricts to a bijection between \(U_n\) and \(F_n^\uparrow\).
    Moreover, for every \(u\in U_n\),
    \(
        P_{u}(q)=\Pi_q(L_n(u)).
    \)
\end{proposition}

%% file: 3_type_A_partDn.tex
\section{Realization of the type \texorpdfstring{\(A\)}{A} subfamily}
\label{sec:type-A-realization}

In this section, we realize the type \(A\) subfamily in Equation~\eqref{eq:main-equation}.

\begin{proposition}\label{prop:proper-A-in-D}
    For \(n\geq 4\),
    \(
        \Pal^{<}(A_n)
        \subseteq \Pal(D_n).
    \)
\end{proposition}

Our strategy is to delete a repeated coordinate from a tuple in \(F_{n+1}^{\uparrow,<}\) and recover the corresponding \(q\)-integer factor using a chain BP decomposition.

\begin{lemma}\label{lem:Fubini-delete}
    Let \(\mathbf a=(a_0,\ldots,a_n)\in F_{n+1}^{\uparrow,<}\).
    Then there exist \(\mathbf b=(b_0,\ldots,b_{n-1})\in F_n^\uparrow\) and \(0\leq r\leq b_{n-1}\) such that
    \[
        \Pi_q(\mathbf a)=[r+1]_q\Pi_q(\mathbf b).
    \]
\end{lemma}

\begin{proof}
    Since \(\mathbf a\neq(0,1,\ldots,n)\), there is an index \(1\leq j\leq n\) such that \(a_{j-1}=a_j\).
    Set \(r=a_j\), and let \(\mathbf b\) be obtained from \(\mathbf a\) by deleting one occurrence of \(r\).
    Since we delete a repeated coordinate, \(\mathbf b\in F_n^\uparrow\) and \(r\) still occurs among its coordinates.
    Thus \(0\leq r\leq b_{n-1}\) and
    \[
        \Pi_q(\mathbf a)=[r+1]_q\Pi_q(\mathbf b).\qedhere
    \]
\end{proof}

\begin{lemma}\label{lem:type-D-extension}
    Let \(\mathbf b=(b_0,\ldots,b_{n-1})\in F_n^\uparrow\), and set \(k=b_{n-1}\).
    Then, for every \(0\leq r\leq k\),
    \[
        [r+1]_q\Pi_q(\mathbf b)\in\Pal(D_n).
    \]
\end{lemma}

\begin{proof}
    Let \(u=L_n^{-1}(\mathbf b)\).
    By \Cref{prop:type-A-Lehmer}, \(u\in U_n\) and \(P_u(q)=\Pi_q(\mathbf b)\).
    By the definition of \(L_n\), exactly \(k\) entries follow \(n\) in the one-line notation of \(u\).
    Since \(u\) is unimodal, its last \(k+1\) entries are decreasing.

    Let \(x\in S_n\) be given by
    \[
        x^{-1}=(n+1-u_n)\cdots(n+1-u_1),
    \]
    so the first \(k+1\) entries of \(x^{-1}\) are decreasing.
    Since \(x^{-1}\) is obtained from \(u\) by a diagram automorphism of \(S_n\) and inversion preserves Bruhat order and length, we have \(P_x(q)=P_u(q)\).
    For every \(0\leq r\leq k\), we have \(c_0(r)x\in W_n\) and, by \Cref{lem:type-A-chain-BP},
    \[
        P_{c_0(r)x}(q)=[r+1]_q\Pi_q(\mathbf b).\qedhere
    \]
\end{proof}

\begin{proof}[Proof of \Cref{prop:proper-A-in-D}]
    By Equation~\eqref{eq:proper-type-A}, it suffices to consider \(\mathbf a\in F_{n+1}^{\uparrow,<}\).
    By \Cref{lem:Fubini-delete}, we have
    \[
        \Pi_q(\mathbf a)=[r+1]_q\Pi_q(\mathbf b)
    \]
    for some \(\mathbf b\in F_n^\uparrow\) and \(0\leq r\leq b_{n-1}\).
    The result follows from \Cref{lem:type-D-extension}.
\end{proof}

%% file: 4_type_D_realizationDn.tex
\section{Realization of the type \texorpdfstring{\(B\)}{B} subfamily}
\label{sec:type-B-realization}

In this section, we prove that \(\Pi_q(\mathcal T_n)\subseteq\Pal(D_n)\).
The key observation is that after a prefix \(\delta_k\), the reflected bound~\eqref{eq:reflected-bound} reduces to the bounded-growth condition \(a_{i+1}\leq a_i+1\).

\begin{lemma}\label{lem:rbg-after-D-prefix}
    Let \(4\leq k\leq n\) and let \(\mathbf a=(\delta_k,a_{k+1},\ldots,a_n)\) be an integer tuple.
    Then \(\mathbf a\in\mathcal C_n\) if and only if \(0\leq a_i\leq a_{i-1}+1\) for all \(k<i\leq n\).
\end{lemma}

\begin{proof}
    The tuple \(\delta_k\) belongs to \(\mathcal C_k\) and its final coordinate is \(a_k=k-1\).
    Let \(k<i\leq n\) and assume inductively that \(a_{i-1}\leq i-2\).
    Then
    \[
        a_{i-1}<2i-3
        \quad\text{and}\quad
        2i-3-a_{i-1}\geq a_{i-1}+1.
    \]
    Hence the rbg condition at index \(i\), together with the coordinate bounds \(0\leq a_i\leq 2i-1\), is equivalent to
    \[
        0\leq a_i\leq a_{i-1}+1.
    \]
    This inequality also gives \(a_i\leq i-1\), allowing us to proceed to the next index.
    The result follows by induction on \(i\).
\end{proof}

Starting with the longest element of \(W_k\), we now use \Cref{lem:BP-decomposition} to realize the remaining coordinates of a tuple in \(\mathcal T_n\).

\begin{lemma}\label{lem:Tn-induction}
    Let \(\mathbf a=(a_1,\ldots,a_n)\in\mathcal T_n\), and choose \(4\leq k\leq n\) such that \((a_1,\ldots,a_k)=\delta_k\).
    Define \(w^{(i)}\in W_i\) for \(k\leq i\leq n\) recursively by
    \[
        w^{(k)}=w_0(W_k)
        \quad\text{and}\quad
        w^{(i)}=c_i(a_i)w^{(i-1)}\quad(k<i\leq n).
    \]
    Then \(P_{w^{(i)}}(q)=\Pi_q(a_1,\ldots,a_i)\) for every \(k\leq i\leq n\).
\end{lemma}

\begin{proof}
    Since \(P_{w^{(k)}}(q)=\Pi_q(\delta_k)\), the case \(k=n\) is immediate.
    Assume \(k<n\).
    By \Cref{lem:rbg-after-D-prefix}, we have \(0\leq a_i\leq a_{i-1}+1\) for \(k<i\leq n\), and hence \(a_i\leq i-1\).
    Since the entries of \((w^{(k)})^{-1}=w_0(W_k)\) are decreasing, \Cref{lem:type-D-chain-BP} implies that \(w^{(k+1)}=c_{k+1}(a_{k+1})w^{(k)}\) is a BP decomposition.
    By repeated application of \Cref{lem:BP-decomposition}, \(w^{(i)}=c_i(a_i)w^{(i-1)}\) is a BP decomposition for every \(k<i\leq n\).
    Thus, by \Cref{lem:type-D-chain-BP},
    \[
        P_{w^{(i)}}(q)=P_{w^{(k)}}(q)\prod_{j=k+1}^i[a_j+1]_q=\Pi_q(a_1,\ldots,a_i).\qedhere
    \]
\end{proof}

We can now prove the main inclusion of this section.
\begin{proposition}\label{prop:Tn-realization}
    We have \(\Pi_q(\mathcal T_n)\subseteq\Pal(D_n)\).
\end{proposition}
\begin{proof}
    For every \(\mathbf a\in\mathcal T_n\), \Cref{lem:Tn-induction} constructs \(w\in W_n\) with \(P_w(q)=\Pi_q(\mathbf a)\).
    This polynomial is a product of \(q\)-integers and hence is palindromic.
\end{proof}

We illustrate the construction in \Cref{lem:Tn-induction} with an example which also shows that the union in Equation~\eqref{eq:main-equation} need not be disjoint.

\begin{example}\label{ex:D6-realization}
    Consider the tuple
    \[
        \mathbf a=(1,3,5,3,4,2)=(\delta_4,4,2)\in\mathcal T_6.
    \]
    Since \(a_5=4\) and \(a_6=2\), the construction in \Cref{lem:Tn-induction} gives
    \begin{align*}
        w^{(4)}&=w_0(W_4)=\overline1\,\overline2\,\overline3\,\overline4,\\
        w^{(5)}&=c_5(4)w^{(4)}=s_1s_2s_3s_4w^{(4)}=\overline2\,\overline3\,\overline4\,\overline5\,1,\\
        w^{(6)}&=c_6(2)w^{(5)}=s_4s_5w^{(5)}=\overline2\,\overline3\,\overline5\,\overline6\,1\,4.
    \end{align*}
    Thus
    \[
        P_{w^{(6)}}(q)=[3]_q[5]_qP_{w_0(W_4)}(q)=\Pi_q(\mathbf a)=[4]_q[6]_q!.
    \]
    On the other hand, rearranging the coordinates of \(\mathbf a\) and adjoining a zero gives
    \[
        \mathbf b=(0,1,2,3,3,4,5)\in F_7^{\uparrow,<}.
    \]
    Since \(\Pi_q(\mathbf a)=\Pi_q(\mathbf b)\), we have
    \(
        [4]_q[6]_q!\in\Pi_q(\mathcal T_6)\cap\Pal^{<}(A_6).
    \)
\end{example}

Although the two subfamilies in Equation~\eqref{eq:main-equation} may intersect, the following lemma shows that the Poincar\'e polynomial of the full flag variety of type \(A_n\) never belongs to \(\Pi_q(\mathcal T_n)\).

\begin{lemma}\label{lem:exclude-longest-A}
    For every \(n\geq4\), we have \([n+1]_q!\notin\Pi_q(\mathcal T_n)\).
\end{lemma}

\begin{proof}
    Suppose that \(\Pi_q(\mathbf a)=[n+1]_q!\) for some \(\mathbf a\in\mathcal T_n\).
    Thus \(a_1,\ldots,a_n\) are the exponents of \(w_0(A_n)\), which are uniquely determined up to permutation~\cite[Section~3]{Slo15}.
    Hence the coordinates of \(\mathbf a\) are a permutation of \(1,\ldots,n\).

    Choose \(4\leq k\leq n\) such that \((a_1,\ldots,a_k)=\delta_k\).
    Since \(a_{k-1}=2k-3\), the value \(2k-4\) must also occur among the coordinates of \(\mathbf a\).
    As \(a_1,\ldots,a_{k-1}\) are odd and \(a_k=k-1<2k-4\), we have \(a_j=2k-4\) for some \(j>k\).
    By \Cref{lem:rbg-after-D-prefix}, the entries increase by at most one at each subsequent step.
    Since \(a_k=k-1\leq2k-5\), the value \(2k-5\) must occur at or after position \(k\), repeating \(a_{k-2}=2k-5\), a contradiction.
\end{proof}

%% file: 5_proof_main_thm_Dn.tex
\section{Proof of the main theorem}
\label{sec:proof}

\Cref{sec:type-A-realization,sec:type-B-realization} establish the inclusion \(\supseteq\) in Equation~\eqref{eq:main-equation}.
We now prove the reverse inclusion.

Our strategy is to apply two factorization rules to a smooth element \(w\in W_n\).
One rule reduces the problem to type \(A\), while the other can be applied repeatedly to reduce the rank.
By considering how this process terminates, we show that \(P_w(q)\) belongs to at least one of the two subfamilies.

\subsection{Two factorization rules in type \texorpdfstring{\(D\)}{D}}

We first establish the two rules, adapted from Billey~\cite[Proposition~6.3]{Bil98}.
We show in \Cref{prop:D-factorization-sufficiency} that, up to inversion and a diagram automorphism, one of these rules applies to every smooth element other than \(w_0(W_n)\).

Recall that \(W_{J_0}=S_n\) and \(W_{J_{n-1}}=W_{n-1}\) are standard parabolic subgroups of~\(W_n\).
We use the elements \(c_0(r)\) and \(c_n(r)\) from \Cref{def:v_min_rep_Sn,def:cr_minrep}, respectively.
\begin{proposition}\label{prop:Billey-factorization-rules-D}
    Let \(n\geq4\) and \(w=w_1\cdots w_n\in W_n\).
    \begin{enumerate}[label=\textup{(D\arabic*)},ref=\textup{(D\arabic*)},leftmargin=*]
        \item\label{rule:D-type-A-exit}
        For \(2\leq d\leq n\), set \(r=d-1\) and \(w'=wc_0(r)\).
        Then \(w_1\) and \(w_d\) are the only negative entries of \(w\) and
        \[
            -w_1>w_2>\cdots>w_d
        \]
        if and only if \(w^{-1}=c_0(r)(w')^{-1}\) is a BP decomposition with respect to \(J_0\).
        \item\label{rule:D-rank-reduction}
        For \(1\leq d\leq n\), set \(r=n-d\) and \(w'=wc_n(r)\).
        Then
        \[
            n=w_d>w_{d+1}>\cdots>w_n
        \]
        if and only if \(w^{-1}=c_n(r)(w')^{-1}\) is a BP decomposition with respect to \(J_{n-1}\).
    \end{enumerate}
    We say that a rule applies with parameter \(r\) and resulting element \(w'\) if its equivalent conditions hold.
    When a rule applies, \(w'\in S_n\) in~\ref{rule:D-type-A-exit} and \(w'\in W_{n-1}\) in~\ref{rule:D-rank-reduction}, and we have the factorization
    \[
        P_w(q)=[r+1]_qP_{w'}(q).
    \]
    Moreover, if \(r\geq1\), then \([r]_q!\) divides \(P_{w'}(q)\).
    Finally, if \(w\) is smooth, then so is \(w'\).
\end{proposition}
\begin{proof}
    In~\ref{rule:D-type-A-exit}, right multiplication by \(c_0(r)\) gives 
    \[
        w'=\overline{w_d}\,\overline{w_1}\,w_2\cdots w_{d-1}w_{d+1}\cdots w_n,
    \]
    where strings with empty index ranges are omitted.
    Thus \(w'\in S_n\) precisely when \(w_1\) and \(w_d\) are the only negative entries of \(w\).

    In~\ref{rule:D-rank-reduction}, we have
    \[
        w'=w_1\cdots w_{d-1}w_{d+1}\cdots w_n w_d.
    \]
    Thus \(w'\in W_{n-1}\) precisely when \(w_d=n\).
    
    Applying \Cref{lem:type-A-chain-BP,lem:type-D-chain-BP} to \(x=(w')^{-1}\) gives the two equivalences, respectively.
    The factorization follows since inversion preserves Bruhat order and length.
    
    To prove that \([r]_q!\) divides \(P_{w'}(q)\), suppose that \(r\geq2\), since the case \(r=1\) is immediate.
    By \Cref{prop:descent_set_type_D}, \(D_R(w')\) contains \(\{s_2,\ldots,s_{d-1}\}\) in~\ref{rule:D-type-A-exit} and \(\{s_d,\ldots,s_{n-2}\}\) in~\ref{rule:D-rank-reduction}.
    In either case, these simple reflections generate a parabolic subgroup of type \(A_{r-1}\).
    The divisibility follows from \Cref{rem:parabolic-divisibility}.

    The last assertion follows from \Cref{lem:parabolic-smoothness}.
\end{proof}

\subsection{The type \texorpdfstring{\(A\)}{A} subfamily}

We show that if either factorization rule applies to a smooth element \(w\) with resulting element \(w'\) and \(P_{w'}(q)\in\Pal(A_{n-1})\), then \(P_w(q)\in\Pal^{<}(A_n)\).

In \Cref{lem:Fubini-delete} we deleted a repeated coordinate.
Here we use divisibility by \([m]_q\) to insert a coordinate equal to \(m\).

\begin{lemma}\label{lem:type-A-factor-extension}
    Let \(\mathbf b=(b_0,\ldots,b_{k-1})\in F_k^\uparrow\) and \(1\leq m\leq k-1\).
    If \([m]_q\) divides \(\Pi_q(\mathbf b)\), then there exists \(\mathbf a\in F_{k+1}^{\uparrow, <}\) such that
    \[
        \Pi_q(\mathbf a)=[m+1]_q\Pi_q(\mathbf b).
    \]
\end{lemma}

\begin{proof}
    We claim that \(m-1\) occurs among the coordinates of \(\mathbf b\).
    This is clear if \(m=1\), since \(b_0=0\).
    Otherwise, evaluating \(\Pi_q(\mathbf b)\) at a primitive \(m\)-th root of unity gives \(m\mid b_j+1\) for some \(j\).
    Thus \(m-1\leq b_{k-1}\), proving the claim since every integer between \(0\) and \(b_{k-1}\) occurs among the coordinates of \(\mathbf b\).
    Inserting \(m\) immediately after the last occurrence of \(m-1\) yields a tuple \(\mathbf a\in F_{k+1}^\uparrow\) satisfying
    \[
        \Pi_q(\mathbf a)=[m+1]_q\Pi_q(\mathbf b).
    \]
    Since \(m\leq k-1\) and \(b_{k-1}\leq k-1\), we have \(a_k\leq k-1\) and hence \(\mathbf a\neq(0,1,\ldots,k)\).
\end{proof}

The divisibility in \Cref{prop:Billey-factorization-rules-D} allows us to apply \Cref{lem:type-A-factor-extension} to construct a tuple in \(F_{n+1}^{\uparrow,<}\).

\begin{proposition}\label{prop:type-A-preservation}
    Let \(n\geq4\) and let \(w\in W_n\) be smooth.
    Suppose that~\ref{rule:D-type-A-exit} or~\ref{rule:D-rank-reduction} applies to \(w\) with parameter \(r\) and resulting element \(w'\).
    If \(P_{w'}(q)\in\Pal(A_{n-1})\), then
    \[
        P_w(q)\in\Pal^{<}(A_n).
    \]
    Moreover, the hypothesis \(P_{w'}(q)\in\Pal(A_{n-1})\) is satisfied whenever~\ref{rule:D-type-A-exit} applies.
\end{proposition}

\begin{proof}
    By \Cref{prop:Billey-factorization-rules-D}, \(w'\) is smooth and \(P_w(q)=[r+1]_qP_{w'}(q)\).
    In particular, if~\ref{rule:D-type-A-exit} applies, then \(w'\in S_n\) and hence \(P_{w'}(q)\in\Pal(A_{n-1})\).

    Suppose that \(P_{w'}(q)\in\Pal(A_{n-1})\).
    By \Cref{thmBS:PalSn-is-fubini}, write \(P_{w'}(q)=\Pi_q(\mathbf b)\) with \(\mathbf b\in F_n^\uparrow\).
    If \(r=0\), put \(\mathbf a=(0,\mathbf b)\).
    Otherwise, \(1\leq r\leq n-1\) and \([r]_q\) divides \(P_{w'}(q)\) by \Cref{prop:Billey-factorization-rules-D}.
    Thus we may take \(\mathbf a\) as in \Cref{lem:type-A-factor-extension} with \(m=r\).
    In both cases, \(\mathbf a\in F_{n+1}^{\uparrow,<}\) and \(P_w(q)=\Pi_q(\mathbf a)\).
    Thus \(P_w(q)\in\Pal^{<}(A_n)\) by~\eqref{eq:proper-type-A}.
\end{proof}

\subsection{The type \texorpdfstring{\(B\)}{B} subfamily}

We now reverse the construction of \Cref{sec:type-B-realization}, allowing inversion and a diagram automorphism at each step.
We show that if successive applications of~\ref{rule:D-rank-reduction} to \(w\in W_n\) lead to the longest element of \(W_k\) for some \(k\geq4\), then \(P_w(q)\in\Pi_q(\mathcal T_n)\).

Let \(\theta\) be the diagram automorphism of \(W_n\) exchanging \(s_0\) and \(s_1\) and fixing all other simple reflections.
Writing \(\tau=\overline{1}2\cdots n\notin W_n\) for the signed permutation changing the sign of \(1\), we have \(\theta(w)=\tau w\tau\).
Thus, in one-line notation, \(\theta(w)\) is obtained from \(w\) by changing the sign of the first entry and the sign of the entry with absolute value \(1\).
Since inversion and \(\theta\) preserve Bruhat order, all elements of
\[
    \mathcal O(w):=\{w,w^{-1},\theta(w),\theta(w^{-1})\}
\]
have the same Poincar\'e polynomial.

Since \(\theta(J_i)=J_i\), we have \(\mathcal O(w)\subseteq W_i\) whenever \(w\in W_i\) and \(3\leq i\leq n\).
We now compare the parameters of two successive applications of~\ref{rule:D-rank-reduction}, allowing these symmetries.

\begin{lemma}\label{lem:D-factor-growth}
    Let \(n\geq5\) and suppose that~\ref{rule:D-rank-reduction} applies to \(w\in W_n\) with parameter \(a\) and resulting element \(z\in W_{n-1}\).
    If~\ref{rule:D-rank-reduction} applies to some \(x\in\mathcal O(z)\) with parameter \(b\), then \(a\leq b+1\).
\end{lemma}

\begin{proof}
    Put \(k=n-1\) and write \(w_d=n\) and \(x_e=k\), so that \(a=n-d\) and \(b=k-e\).
    It suffices to show that \(e\leq d\).
    We may assume \(e>1\) and \(k>d\), since otherwise the inequality is immediate.

    By~\ref{rule:D-rank-reduction}, we have \(z=w_1\cdots w_{d-1}w_{d+1}\cdots w_n\).
    In particular,
    \begin{equation}\label{eq:z_suffix}
        k\geq z_d>z_{d+1}>\cdots>z_k.
    \end{equation}
    Since \(e,k\neq 1\), we have \((\theta(x))_e=x_e=k\).
    Thus, as \(x\in\mathcal O(z)\), we have either \(z_e=k\) or \((z^{-1})_e=k\).

    In the first case, if \(e>d\), then \(z_d>z_e=k\), contradicting~\eqref{eq:z_suffix}.
    In the second case, \(z_k=e\), so~\eqref{eq:z_suffix} becomes
    \[
        k\geq z_d>z_{d+1}>\cdots>z_k=e.
    \]
    Hence \(z_d,z_{d+1},\ldots,z_k\) are \(k-d+1\) distinct elements of \(\{e,e+1,\ldots,k\}\), giving \(k-d+1\leq k-e+1\).
    In either case, \(e\leq d\), as desired.
\end{proof}

\begin{proposition}\label{prop:D-termination}
    Let \(4\leq k\leq n\) and consider a sequence
    \[
        w^{(n)},w^{(n-1)},\ldots,w^{(k)},
    \]
    where \(w^{(n)}\in W_n\) and, for \(k+1\leq i\leq n\), rule~\ref{rule:D-rank-reduction} is applied to some \(x^{(i)}\in\mathcal O(w^{(i)})\) with parameter \(a_i\) and resulting element \(w^{(i-1)}\in W_{i-1}\).
    If \(w^{(k)}=w_0(W_k)\), then \(P_{w^{(n)}}(q)\in\Pi_q(\mathcal T_n)\).
\end{proposition}

\begin{proof}
    Note that \(P_{x^{(i)}}(q)=P_{w^{(i)}}(q)\) for \(k<i\leq n\) and \(P_{w^{(k)}}(q)=\Pi_q(\delta_k)\).
    For \(k+1\leq i\leq n\), \Cref{prop:Billey-factorization-rules-D} gives the factorization
    \[
        P_{w^{(i)}}(q)=[a_i+1]_qP_{w^{(i-1)}}(q).
    \]
    Iterating this identity gives
    \[
        P_{w^{(n)}}(q)=\Pi_q(\delta_k)\Pi_q(a_{k+1},\ldots,a_n)=\Pi_q(\mathbf a),
    \]
    where \(\mathbf a=(\delta_k,a_{k+1},\ldots,a_n)\).
    In particular, \(a_k=k-1\).
    By \Cref{lem:rbg-after-D-prefix}, it suffices to show that \(a_i\leq a_{i-1}+1\) for all \(k<i\leq n\).
    For \(k+1<i\leq n\), \Cref{lem:D-factor-growth} gives \(a_i\leq a_{i-1}+1\).
    It remains to consider the boundary case \(i=k+1\) when \(k<n\).
    Let \(d\) be such that \(x^{(k+1)}_d=k+1\).
    Then~\ref{rule:D-rank-reduction} gives
    \(
        a_{k+1}=k+1-d\leq k=a_k+1.
    \)
\end{proof}

\begin{example}\label{ex:D6-reduction}
    Let \(w^{(4)},w^{(5)},w^{(6)}\) be as in \Cref{ex:D6-realization}.
    We now recover the corresponding tuple by successive applications of~\ref{rule:D-rank-reduction}.
    Since neither \(w^{(6)}\) nor \(\theta(w^{(6)})\) contains the entry \(6\), we consider
    \[
        (w^{(6)})^{-1}=5\,\overline1\,\overline2\,6\,\overline3\,\overline4.
    \]
    Applying~\ref{rule:D-rank-reduction} to \((w^{(6)})^{-1}\) with parameter \(a_6=6-4=2\) gives
    \(
        5\,\overline1\,\overline2\,\overline3\,\overline4=(w^{(5)})^{-1}.
    \)
    Applying~\ref{rule:D-rank-reduction} again with parameter \(a_5=5-1=4\) gives
    \(
        \overline1\,\overline2\,\overline3\,\overline4=w_0(W_4).
    \)
    Thus we recover the tuple
    \(
        (\delta_4,a_5,a_6)=(1,3,5,3,4,2).
    \)
\end{example}

\subsection{Sufficiency of the two factorization rules}

It remains to show that, up to inversion and \(\theta\), every smooth element other than the longest element satisfies at least one of the two factorization rules.

\begin{proposition}\label{prop:D-factorization-sufficiency}
    Let \(n\geq4\) and let \(w\in W_n\) be smooth.
    If \(w\neq w_0(W_n)\), then some \(x\in\mathcal O(w)\) satisfies~\ref{rule:D-type-A-exit} or~\ref{rule:D-rank-reduction}.
\end{proposition}

Before its proof, we need some lemmas.
The following result shows that~\ref{rule:D-rank-reduction} suffices in type \(A\), up to inversion.

\begin{lemma}[Oh--Postnikov--Yoo~{\cite[Proposition~18]{OPY08}}]\label{lem:type-A-rank-reduction}
    Let \(y\in S_n\) be smooth.
    Then either \(y\) or \(y^{-1}\) is decreasing from \(n\) onwards.
    In particular, if \(n\geq4\), then either \(y\) or \(y^{-1}\) satisfies~\ref{rule:D-rank-reduction}.
\end{lemma}

We first consider the case where \(w\) does not have full support.

\begin{lemma}\label{lem:D-proper-support}
    Let \(n\geq4\) and let \(w\in W_n\) be smooth.
    If \(S(w)\neq S\), then some \(x\in\mathcal O(w)\) satisfies~\ref{rule:D-rank-reduction}.
\end{lemma}

\begin{proof}
    Applying \(\theta\) if necessary, we may assume that \(s_j\notin S(w)\) for some \(j\neq1\).
    
    Set \(I=\{s_{j+1},\ldots,s_{n-1}\}\).
    Since \(s_j\notin S(w)\), we have
    \[
        w\in W_{S\setminus\{s_j\}}
        =W_{S\setminus(I\cup\{s_j\})}\times W_I.
    \]
    Thus \(w=ay=ya\), where \(y\in W_I\subseteq S_n\) and \(a\) fixes \(\{j+1,\ldots,n\}\).
    See \Cref{fig:D6-support} for two possible scenarios.
    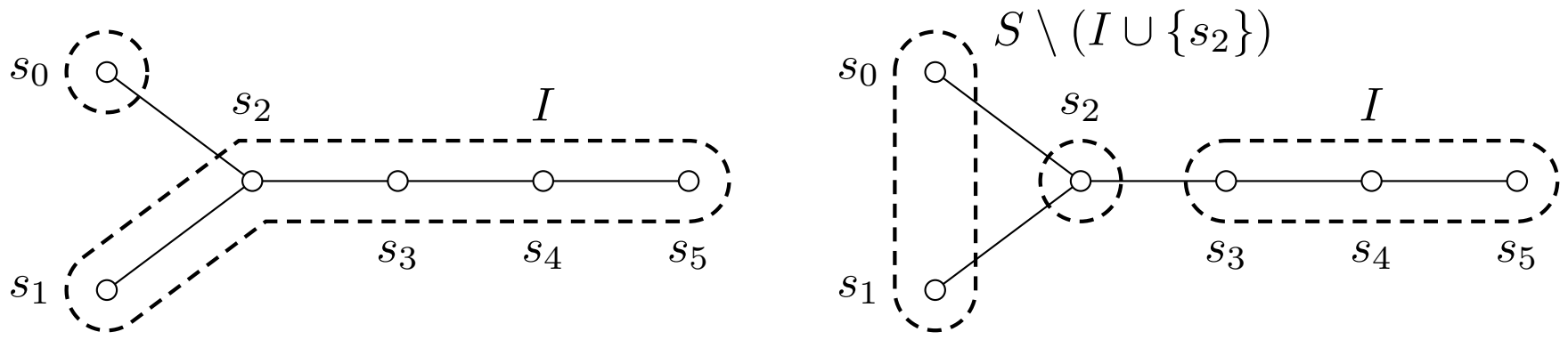
\begin{figure}[htbp]
        \centering
        \begin{tikzpicture}
            [
                vertex/.style={circle,draw,fill=white,inner sep=0pt,
                               outer sep=0pt,minimum size=4.2pt},
                tube/.style={thick,densely dashed}
            ]
            \foreach \offset in {0,6.15}{
                \begin{scope}[xshift=\offset cm]
                    \node[vertex] (s0) at (0,0.81) {};
                    \node[vertex] (s1) at (0,-0.81) {};
                    \foreach \i in {2,...,5}
                        \node[vertex] (s\i) at ({1.08*(\i-1)},0) {};
                    \draw (s0)--(s2) (s1)--(s2)
                          (s2)--(s3)--(s4)--(s5);
                    \foreach \i in {0,1}
                        \node at (-0.57,{0.81-1.62*\i}) {$s_{\i}$};
                    \node at (1.08,0.55) {$s_2$};
                    \foreach \i in {3,...,5}
                        \node at ({1.08*(\i-1)},-0.55) {$s_{\i}$};
                    \node at (3.24,0.57) {$I$};
                \end{scope}
            }
        
            % j=0
            \draw[tube] (0,0.81) circle (0.30);
            \draw[tube] (-0.18,-0.57) -- (0.98,0.30) -- (4.32,0.30)
                arc (90:-90:0.30) -- (1.18,-0.30) -- (0.18,-1.05)
                arc (-53.13:-233.13:0.30) -- cycle;        
            % j=2
            \begin{scope}[xshift=6.15cm]
                \draw[tube] (1.08,0) circle (0.30);
                \draw[tube] (-0.30,0.81) arc (180:0:0.30)
                    -- (0.30,-0.81) arc (0:-180:0.30) -- cycle;
                \draw[tube] (2.16,0.30) -- (4.32,0.30)
                    arc (90:-90:0.30) -- (2.16,-0.30)
                    arc (-90:-270:0.30) -- cycle;
                \node at (1.47,1.1) {$S\setminus(I\cup\{s_2\})$};
            \end{scope}
        \end{tikzpicture}
        \caption{The cases \(j=0\) (left) and \(j=2\) (right) in \(W_6\).}
        \label{fig:D6-support}
    \end{figure}

    Since \(S(a)\cap I=\varnothing\), we have \(a\in W^I\), so \(w=ay\) is a parabolic decomposition with respect to \(I\).
    Thus \(y\) is smooth by \Cref{lem:parabolic-smoothness}.
    By \Cref{lem:type-A-rank-reduction}, replacing \(w\) by \(w^{-1}\) if necessary, we may assume that \(y\) satisfies~\ref{rule:D-rank-reduction}.
    Since \(w_i=y_i\) for \(j+1\leq i\leq n\), so does \(w\).
\end{proof}

The proof of Case~1 below follows the argument sketched by Slofstra in~\cite[(d.4)]{Slo15}.

\begin{proof}[Proof of \Cref{prop:D-factorization-sufficiency}]
    By \Cref{lem:D-proper-support}, we may assume that \(S(w)=S\).
    In particular, \(\ell(w)\geq n\geq4\).
    By~\cite[Theorem~4.2 and~(d.2)]{Slo15}, up to inversion we have a BP decomposition \(w=vu\) with respect to \(J=S\setminus\{s\}\) for some \(s\in\{s_0,s_1,s_{n-1}\}\), where \(u\) is smooth and \(v\) is the maximum element of \(W_{S(v)}\cap W^J\).

    By \Cref{lem:BP-proper-connected-support}, \(S(v)\) is a proper connected subset of \(S\) containing \(s\).
    We split the proof into two cases according to whether \(S(v)\) contains both \(s_0\) and \(s_1\).

    \medskip
    \noindent\textbf{Case 1.} Suppose that \(S(v)\) omits \(s_0\) or \(s_1\).
    Set \(r=|S(v)|\).
    Since \(S(v)\) is connected and contains \(s\), the parabolic subgroup \(W_{S(v)}\) is of type \(A_r\), with \(s\) at one end of its Coxeter graph.
    Thus \(W_{S(v)}\cap W^J\) has cardinality \((r+1)!/r!=r+1\).
    
    If \(s\in\{s_0,s_1\}\), applying \(\theta\) if necessary, we may assume that \(s=s_0\).
    Then \(S(v)=\{s_0,s_2,\ldots,s_r\}\), so \Cref{lem:type-A-chain} gives \(v=c_0(r)\).
    If \(s=s_{n-1}\), applying \(\theta\) if necessary, we may assume that \(s_0\notin S(v)\).
    Then \(S(v)=\{s_{n-r},\ldots,s_{n-1}\}\), so \Cref{thm:Stembridge} gives \(v=c_n(r)\).
    By \Cref{prop:Billey-factorization-rules-D}, \(w^{-1}\) satisfies~\ref{rule:D-type-A-exit} or~\ref{rule:D-rank-reduction}, respectively.
        
    \medskip
    \noindent\textbf{Case 2.} Suppose that \(\{s_0,s_1\}\subseteq S(v)\).
    Since \(S(v)\) is connected and proper, we have \(S(v)=J_k\) for some \(3\leq k<n\).
    This forces \(s\in\{s_0,s_1\}\), so applying \(\theta\) if necessary, we may assume that \(s=s_0\) and hence \(J=J_0\).
    Thus \(u\in S_n\) and \(v\in W_k\cap W^{J_0}\).
    By \Cref{rem:type-A-minimal-representatives}, \(v\) is increasing, and since \(v\in W_k\), it fixes \(k+1,\ldots,n\).

    If \(u\) satisfies~\ref{rule:D-rank-reduction}, so does \(w=vu\), since \(w_i=v_{u_i}\) for all \(i\), and \(v\) is increasing and fixes \(n\).
    Otherwise, by \Cref{lem:type-A-rank-reduction}, \(z=u^{-1}\) satisfies \(n=z_d>\cdots>z_n\) for some \(d\).
    By \Cref{thm:BP-criterion}, we have
    \[
        S(v)\cap J_0=\{s_1,\ldots,s_{k-1}\}\subseteq D_L(u).
    \]
    \Cref{prop:descent_set_type_D} gives \(z_1>\cdots>z_k\).
    Thus \(d=1\) or \(d>k\).
    If \(d=1\), then \(z=u=w_0(S_n)\), so \(u\) satisfies~\ref{rule:D-rank-reduction}, a contradiction.
    Hence \(d>k\).
    Since \(v\in W_k\), the element \(w^{-1}=zv^{-1}\) agrees with \(z\) from position \(d\) onwards and hence satisfies~\ref{rule:D-rank-reduction}.
\end{proof}

\begin{example}
    We illustrate Case~2 of the proof of \Cref{prop:D-factorization-sufficiency}.
    In \(W_5\), consider
    \[
        w=w_0(W_4)s_4=\overline{1}\,\overline{2}\,\overline{3}\,5\,\overline{4}.
    \]
    By \Cref{rem:type-A-minimal-representatives}, to find the parabolic decomposition \(w=vu\) with respect to \(J_0\), we look for a permutation \(u\in S_5\) such that \(wu^{-1}\) is increasing:
    \[
        v=wu^{-1}=\overline{4}\,\overline{3}\,\overline{2}\,\overline{1}\,5,
        \qquad
        u=43251,
        \qquad
        u^{-1}=53214.
    \]
    Note that \(v=w_0(W_4)w_0(S_4)\) is the maximum element of \(W_4\cap W^{J_0}\) and is not of the form \(c_0(r)\).
    We have \(S(v)=J_4\) and
    \[
        S(v)\cap J_0=\{s_1,s_2,s_3\}=D_L(u),
    \]
    so this is a BP decomposition by \Cref{thm:BP-criterion}.
    However, the corresponding parabolic Bruhat interval is not a chain, since
    \[
        P_v^{J_0}(q)
        =\frac{P_{w_0(W_4)}(q)}{P_{w_0(S_4)}(q)}
        =\frac{[2]_q[4]_q^2[6]_q}{[2]_q[3]_q[4]_q}
        =[4]_q(1+q^3).
    \]
    Now \(u\) satisfies~\ref{rule:D-rank-reduction} with \(d=4\).
    Since \(v\) is increasing and fixes \(5\), we have
    \[
        w_4=v_5=5>v_1=\overline{4}=w_5.
    \]
    Thus \(w\) also satisfies~\ref{rule:D-rank-reduction}, giving
    \[
        P_w(q)=[2]_qP_{w_0(W_4)}(q)=[2]_q^2[4]_q^2[6]_q.
    \]
\end{example}

\subsection{Proof of \texorpdfstring{\Cref{thm:main}}{Theorem~\ref{thm:main}}}
By \Cref{prop:proper-A-in-D,prop:Tn-realization}, we have
\[
    \Pi_q(\mathcal T_n)\cup \Pal^{<}(A_n)\subseteq\Pal(D_n).
\]

For the reverse inclusion, let \(w^{(n)}\in W_n\) be smooth.
By \Cref{prop:D-factorization-sufficiency}, either \(w^{(n)}=w_0(W_n)\) or some \(x^{(n)}\in\mathcal O(w^{(n)})\) satisfies~\ref{rule:D-type-A-exit} or~\ref{rule:D-rank-reduction}.
Whenever possible, we choose \(x^{(n)}\) satisfying~\ref{rule:D-rank-reduction} and apply this rule to obtain \(w^{(n-1)}\in W_{n-1}\).
Since inversion and \(\theta\) preserve smoothness, \(w^{(n-1)}\) is smooth by \Cref{prop:Billey-factorization-rules-D}.
Thus we may repeat the argument in rank \(n-1\), provided that \(n-1\geq4\).

Continuing in this way, we obtain a sequence of smooth elements
\[
    w^{(n)},w^{(n-1)},\ldots,w^{(k)}
\]
with \(k\geq3\), where at each step we have applied~\ref{rule:D-rank-reduction} to some \(x^{(i)}\in\mathcal O(w^{(i)})\).

Suppose first that this process terminates at \(w^{(k)}=w_0(W_k)\) for some \(k\geq4\).
Then \Cref{prop:D-termination} gives \(P_{w^{(n)}}(q)\in\Pi_q(\mathcal T_n)\).

Otherwise, either \(k=3\) or only~\ref{rule:D-type-A-exit} is available in rank \(k\).
In the former case, \(P_{w^{(k)}}(q)\in\Pal(A_k)\), since \(W_3\cong W(A_3)\).
In the latter case, applying~\ref{rule:D-type-A-exit} to some \(x^{(k)}\in\mathcal O(w^{(k)})\) gives a smooth element in \(S_k\), whose Poincar\'e polynomial belongs to \(\Pal(A_{k-1})\).
Thus, in this case, \Cref{prop:type-A-preservation} gives the stronger conclusion
\[
    P_{w^{(k)}}(q)=P_{x^{(k)}}(q)\in\Pal^{<}(A_k).
\]

If \(k=n\), this is the desired conclusion.
Suppose that \(k<n\).
We have shown that \(P_{w^{(k)}}(q)\in\Pal(A_k)\).
Since \(P_{x^{(i)}}(q)=P_{w^{(i)}}(q)\) for every \(k<i\leq n\), applying \Cref{prop:type-A-preservation} successively to \(x^{(k+1)},\ldots,x^{(n)}\) gives
\[
    P_{w^{(n)}}(q)\in\Pal^{<}(A_n).
\]
This proves the reverse inclusion and hence Equation~\eqref{eq:main-equation}.

Since \([n+1]_q!\notin\Pi_q(\mathcal T_n)\) by \Cref{lem:exclude-longest-A}, intersecting both sides of~\eqref{eq:main-equation} with \(\Pal(A_n)\) gives the second equality.
\qed

%% file: acknowledgementsDn.tex
\section*{Acknowledgments}

I thank Paolo Sentinelli for interesting discussions and Sara Billey for helpful correspondence concerning her factorization rules.

\section*{Declaration of generative AI use}

In preparing this work, I used \textbf{ChatGPT Plus} (5.6, 6, 6.2, and 6.3 Astra) for mathematical exploration, computational experiments, literature searches, and assistance with the proofs and exposition.

My SageMath experiments suggested that \(\Pal(D_n)\subseteq\Pal(B_n)\).
This led me to believe that an elegant answer in type \(D\) could be obtained using my classification in type \(B\)~\cite{Bur26}.
I asked ChatGPT to run computational tests until it arrived at a conjectural classification.

ChatGPT generated the TikZ code for \Cref{fig:Dn-Coxeter,fig:D6-support}.

ChatGPT suggested the inductive construction in \Cref{lem:Tn-induction} and the main ideas for proving \Cref{lem:BP-proper-connected-support}.
I also asked ChatGPT to draw on arguments in~\cite{Slo15,RS16} to produce a proof of \Cref{prop:D-factorization-sufficiency}, which I then simplified considerably.

I share some of the concerns expressed by Nathan Williams in~\cite[Appendix~A]{Wil26} regarding the readability of AI-assisted mathematical papers.
I devoted considerable effort to understanding, simplifying, and rewriting every AI-generated proof that I retained.

I take full responsibility for the mathematical correctness, the proper attribution of ideas, and the quality of the exposition of this paper.

%% file: mainDn.bbl
\begin{thebibliography}{99}

% Mandatory line break at the start

\bibitem{AGR26}
A.~Adams-Jessmore, S.~T.~Griffin, and T.~Ryan,
\emph{Face rings and the cohomology of unions of Schubert varieties},
arXiv:2611.15065v1, 2026.

\bibitem{AR18}
T.~Alland and E.~Richmond,
\emph{Pattern avoidance and fiber bundle structures on Schubert varieties},
J. Combin. Theory Ser. A \textbf{154} (2018), 533--550.

\bibitem{AC12}
E.~Akyildiz and J.~B. Carrell,
\emph{Betti numbers of smooth Schubert varieties and the remarkable
formula of Kostant, Macdonald, Shapiro, and Steinberg},
Michigan Math. J. \textbf{61} (2012), no.~3, 543--553.

\bibitem{Bil98}
S.~C. Billey,
\emph{Pattern avoidance and rational smoothness of Schubert varieties},
Adv. Math. \textbf{139} (1998), no.~1, 141--156.

\bibitem{BP05}
S.~C. Billey and A.~Postnikov,
\emph{Smoothness of Schubert varieties via patterns in root subsystems},
Adv. in Appl. Math. \textbf{34} (2005), no.~3, 447--466.

\bibitem{BMT26}
A.~Bishop, E.~Mili\'cevi\'c, and A.~Thomas,
\emph{Cubulation of {B}ruhat graphs},
arXiv:2504.03046v2, 2026.

\bibitem{BB05}
A.~Bj\"orner and F.~Brenti,
\emph{Combinatorics of Coxeter groups},
Graduate Texts in Mathematics, vol.~231,
Springer, New York, 2005.

\bibitem{BE09}
A.~Bj{\"o}rner and T.~Ekedahl,
\emph{On the shape of Bruhat intervals},
Ann. of Math. (2) \textbf{170} (2009), no.~2, 799--817.

\bibitem{BS26}
D.~Bolognini and P.~Sentinelli,
\emph{The Lehmer complex of a Bruhat interval},
arXiv:2501.03037v6, 2026.

\bibitem{Bur26}
G.~Burrull,
\emph{Palindromic Poincar\'e polynomials in \(B_n\)},
arXiv:2607.07659v3, 2026.

\bibitem{BLZZ26}
G.~Burrull, Z.~A.~Li, S.~Zeng, and X.~Zhang,
\emph{On the asymmetry polynomial of Schubert varieties},
arXiv:2611.24751v1, 2026.

\bibitem{Car94}
J.~B. Carrell,
\emph{The Bruhat graph of a Coxeter group, a conjecture of Deodhar, and rational smoothness of Schubert varieties},
in \emph{Algebraic groups and their generalizations: classical methods}, Proc. Sympos. Pure Math. \textbf{56}, Part 1, Amer. Math. Soc., Providence, RI, 1994, pp.~53--61.

\bibitem{CK03}
J.~B. Carrell and J.~Kuttler,
\emph{Smooth points of $T$-stable varieties in $G/B$ and the Peterson map},
Invent. Math. \textbf{151} (2003), no.~2, 353--379.

\bibitem{Gas98}
V.~Gasharov,
\emph{Factoring the Poincar\'e polynomials for the Bruhat order on \(S_n\)},
J. Combin. Theory Ser. A \textbf{83} (1998), no.~1, 159--164.

\bibitem{GG26}
C.~Gaetz and Y.~Gao,
\emph{Billey--Postnikov posets, rationally smooth Schubert varieties, and
Poincar\'e duality},
arXiv:2512.08168v2, 2026.

\bibitem{Ker99}
A.~Kerber,
\emph{Applied finite group actions},
2nd ed., Algorithms and Combinatorics, vol.~19,
Springer, Berlin, 1999.

\bibitem{Lak76}
V.~Lakshmibai,
\emph{Kempf varieties},
J. Indian Math. Soc. (N.S.) \textbf{40} (1976), no.~1--4, 299--349.

\bibitem{Man01}
L. Manivel, \emph{Symmetric functions, Schubert polynomials and degeneracy loci}, SMF/AMS Texts and Monographs, vol.~3, Amer. Math. Soc., 2001.

\bibitem{MOY19}
R.~McAlmon, S.~Oh, and H.~Yoo,
\emph{Palindromic intervals in {B}ruhat order and hyperplane arrangements},
arXiv:1904.11048 (2019).

\bibitem{New23}
J.~Newton,
\emph{Classifying quotients on Coxeter groups by isomorphism in Bruhat order},
arXiv:2303.06619v1, 2023.

\bibitem{OPY08}
S.~Oh, A.~Postnikov, and H.~Yoo,
\emph{{B}ruhat order, smooth {S}chubert varieties, and hyperplane arrangements},
J. Combin. Theory Ser. A \textbf{115} (2008), no.~7, 1156--1166.

\bibitem{OR22}
S.~Oh and E.~Richmond,
\emph{The parabolic coset structure of {B}ruhat intervals in {C}oxeter groups},
arXiv:2204.11959 (2022).

\bibitem{OR26}
S.~Oh and E.~Richmond,
\emph{Coxeter groups and Billey--Postnikov decompositions},
in \emph{Handbook of Combinatorial Algebraic Geometry: Subvarieties of the Flag Variety}, CRC Press, 2026.

\bibitem{OY10}
S.~Oh and H.~Yoo,
\emph{{B}ruhat order, rationally smooth {S}chubert varieties, and hyperplane arrangements},
Discrete Math. Theor. Comput. Sci. Proc. \textbf{AN} (2010), 965--972.

\bibitem{RS14}
E.~Richmond and W.~Slofstra,
\emph{Rationally smooth elements of Coxeter groups and triangle group avoidance},
J. Algebraic Combin. \textbf{39} (2014), 659--681.

\bibitem{RS16}
E.~Richmond and W.~Slofstra,
\emph{Billey--Postnikov decompositions and the fibre bundle structure of
Schubert varieties},
Math. Ann. \textbf{366} (2016), no.~1--2, 31--55.

\bibitem{Slo15}
W.~Slofstra,
\emph{Rationally smooth Schubert varieties and inversion hyperplane arrangements},
Adv. Math. \textbf{285} (2015), 709--736.

\bibitem{Ste97}
J.~R.~Stembridge,
\emph{Some combinatorial aspects of reduced words in finite Coxeter groups},
Trans. Amer. Math. Soc. \textbf{349} (1997), no.~4, 1285--1332.

\bibitem{Wil26}
N.~Williams,
\emph{Chataland: Pure noncrossing spaces},
arXiv:2612.32697 (2026).

% mandatory line break at the end

\end{thebibliography}
